\documentclass[12pt]{amsart}

\usepackage{kotex}
\usepackage{amsmath,amssymb,latexsym}
\usepackage{footnote}
\usepackage{fullpage}
\usepackage{etoolbox}
\usepackage[inline]{enumitem} 
\usepackage[table]{xcolor}
\usepackage{color}
\usepackage[colorlinks,linkcolor=blue,citecolor=magenta, pagebackref]{hyperref}
\usepackage{soul}
\usepackage{microtype}
\usepackage{yhmath}
\usepackage{graphicx}
\usepackage{stackrel}
\usepackage{mathtools}
\usepackage{array}
\usepackage{float}
\usepackage{complexity}
\usepackage[sharp]{easylist}
\usepackage{tikz}
\usepackage[normalem]{ulem}
\usepackage[margin=1in]{geometry}
\usepackage{subcaption}
\usetikzlibrary{arrows.meta}

\renewcommand{\geq}{\geqslant}
\renewcommand{\leq}{\leqslant}

\def\ds{\displaystyle}

\usepackage[T1]{fontenc}
\usepackage{stmaryrd}
\usepackage{bbm}
\usepackage{bm}
\usepackage{mathrsfs}
\usepackage{relsize}
\usepackage{siunitx}

\newtheorem{theorem}{Theorem}
\newtheorem{proposition}{Proposition}
\newtheorem{lemma}{Lemma}
\theoremstyle{definition}
\newtheorem{example}{Example}
\theoremstyle{plain}

\def\E{\mathbb{E}}

\def\R{\mathbb{R}}
\def\P{\mathbb{P}}
\def\Rbar{\overline{\mathbb{R}}}

\def\rlt{r_t^{\textup{left}}}
\def\rrt{r_t^{\textup{right}}}

\title{Optimal inventory trading under exogenous random interventions}

\author{Fr\'ed\'eric Meunier}
\address{Fr\'ed\'eric Meunier, CERMICS, ENPC, Institut Polytechnique de Paris, Marne-la-Vallée, France.}
\email{frederic.meunier@enpc.fr}

\author{Rose Sossou Edou}
\address{Rose Sossou Edou, CERMICS and LVMT, ENPC, Institut Polytechnique de Paris, Marne-la-Vallée, France.}
\email{rose.sossou-edou@enpc.fr}

\begin{document}

\begin{abstract}
We study a finite-horizon stochastic one-commodity trading problem in which a decision maker controls an inventory subject to capacity and rate constraints, while an exogenous random intervention may add to or remove inventory at each period. The decision maker observes past market prices and past interventions, but must choose the trading quantity before observing the current price and intervention. Feasibility is required for every possible realization of the interventions.

We first characterize the initial inventory levels from which the problem is feasible. This characterization depends only on the ranges of the exogenous interventions and can be computed in linear time. We then show that, when the terminal cost is convex and continuous, there exists an optimal policy with a simple target-inventory structure: at each period, the inventory is moved as close as possible to a target level, subject to the feasibility constraints. The target depends on the conditional distribution of future prices and on the distribution of the exogenous intervention. When the price process is Markovian, it depends only on the current price, and when prices are independent, it is deterministic. We further derive a bang-bang optimal policy when the inventory variation constraint is removed and discuss the special case of martingale prices. The model is motivated by the operation of battery energy storage systems participating simultaneously in reserve and intraday electricity markets.
\end{abstract}



\maketitle

\section{Introduction}
\label{sec:typesetting-summary}
\subsection{Context}

Consider the following finite-horizon one-commodity stock-exchange problem. There is a market where a commodity can be bought or sold. The market prices of the commodity follow a random process. A manager starts with some amount of the commodity. At the beginning of each period of the horizon, the manager decides to buy or sell some amount of the inventory. At that point, the manager has perfect knowledge of the inventory level and the past prices. There is also a holding cost. The goal is to minimize the expected total cost.

Charnes, Drèze, and Miller~\cite{charnes1966decision} are probably the first to study this kind of problem, which they call a ``warehousing problem.'' Since then, these problems have been considered by several authors, with some variations, notably Rempa{\l}a~\cite{rempala1994optimal}, Secomandi~\cite{secomandi2010optimal}, and Zhou et al.~\cite{zhou2016electricity}. The last two papers were motivated by the challenges raised in electricity markets by the increasing use of renewable energy. These authors have shown that, in many cases, there is an optimal policy with a very specific structure. Roughly speaking, the optimal policy can be described by some target inventory levels to which the decision maker has to bring the current inventory as close as possible. Moreover, these target levels are often determined by very few data, and in some cases, they are given by closed-form formulas.
This situation is reminiscent of the celebrated base-stock (order-up-to) policies
for periodic-review inventory problems~\cite{porteus2002foundations}, with the
difference that here the target is projected onto a state-dependent feasible
interval.

In this work, we consider a similar problem, also motivated by the new challenges of electricity markets. The main difference from previous works in this area is the presence of an exogenous random action on the inventory, which can be described as follows. In addition to the manager, there is another actor, namely the owner of the inventory. This owner can add some amount of the commodity to, or remove some amount from, the inventory without consulting the manager. The manager's constraint is to maintain the inventory at a level that allows the owner to perform this action. However, the owner informs the manager in advance of the maximal amount it may add to or remove from the inventory in each period. We also consider other, less crucial differences, such as the presence of an arbitrary final cost and the fact that the current market price is revealed after the decision has been made for a given period.

This problem is motivated by the situation faced by the owner of a battery who wants to value their battery on electricity reserve and intraday markets; see the discussion below (Section~\ref{subsec:appli}). The presence of an exogenous random action might be expected to destroy the simple structure of the optimal policy. Our main finding is that, despite the fact that this action cannot be controlled by the manager, the optimal policy retains the same appealing structural properties.

Exogenous random actions on an inventory are of course not new. The random demand of classical inventory models~\cite{porteus2002foundations} and the random inflows of hydroelectric reservoirs~\cite{little1955use} are well-known examples. However, in these models, unmet demand is backlogged or lost, and excess water is spilled, at some cost. In our problem, the constraints have to be satisfied for every realization of the exogenous action, and this action can both add and remove inventory. The participation of batteries simultaneously in energy and reserve markets has also been considered by several authors, mostly from a computational point of view~\cite{cheng2016co,kazemi2017operation,seifert2024coordinated}. The closest work is probably the one by Lauinger et al.~\cite{lauinger2024frequency}, who derive an analytical solution for a storage operator providing frequency regulation and trading on the day-ahead market, with robust delivery guarantees.

To the best of our knowledge, our problem is the first one that combines the following four features: the decisions are trades at uncertain prices, as in storage arbitrage~\cite{harsha2015optimal,secomandi2010optimal,zhou2016electricity}; an exogenous random action modifies the inventory, as in reserve provision~\cite{cheng2016co,lauinger2024frequency}; the constraints have to be satisfied for every realization of this action, as in robust reachability problems~\cite{bertsekas1972infinite}; and the goal is to minimize an expected cost, as in stochastic dynamic programming~\cite{bertsekas1978stochastic}, and not a worst-case cost over the probability distributions, as in robust dynamic programming~\cite{iyengar2005robust,nilim2005robust}. When the exogenous action is deterministic, it can be merged with the decision of the manager, and we are back to the classical problem; Theorem~\ref{thm:struc} then reduces to the results of~\cite{charnes1966decision,rempala1994optimal,secomandi2010optimal}. When it is random, this is not possible anymore: the range of the action reduces the set of feasible decisions, while the expected cost depends on its whole distribution. Theorem~\ref{thm:struc} shows that these two effects can be separated: the distribution of the action only affects the target, while the current inventory only affects the interval on which this target is projected.

\subsection{Model}

We consider a single-commodity inventory over periods $t=1,2,\ldots,T$. No lost sales are considered and there is a maximal capacity $S$, and so denoting $s_t$ the inventory at the end of period $t$, we have the constraint $s_t \in [0,S]$. At the beginning of each period $t$, the manager decides to sell or buy a quantity $x_t$, a random amount $R_t$, called {\em reserve}, is removed or added, and the inventory is updated accordingly:
\begin{equation}\label{eq:dyn}
    s_t = s_{t-1} + x_t + R_t \, .
\end{equation}
(Note that negative $x_t$ or $R_t$ means selling or removing, and positive $x_t$ or $R_t$ means buying or adding.) There is an extra condition $|x_t + R_t| \leq C$, which, according to equation~\eqref{eq:dyn}, can be interpreted as a bound on the maximal variation of the inventory. (The motivation of such a condition might be difficult to find for most inventory problems, but it is motivated by applications to electricity markets; see Section~\ref{subsec:appli}.)
We assume that the constraints have to be satisfied for every possible value of the $R_t$ in their range (defined below), and not only almost surely. For electricity reserve markets, this is the relevant assumption, since the probability distributions of the $R_t$ are not perfectly known in that context while their range is set by a contract.

 The cost over period $t$ has two components: one related to trading and one related to holding. The component related to trading is of the form $P_t x_t$, where $P_t$ is the unit market price. The component related to holding can be written as $h_ts_t$, where $h_t$ is the (deterministic) unit holding cost. We assume further that there is an extra final cost $\psi(s_T)$ depending on the final inventory $s_T$. Here $\psi$ is an arbitrary measurable map $\R_+ \to \R_+$. At this stage, we make no other assumption on $\psi$. However, the results will require some extra assumptions, the weakest of which will simply be that $\psi$ is also bounded.

The market prices $P_t$ follow an arbitrary random process known to the manager. The reserves $R_t$ are mutually independent random variables, independent of the price process, whose distributions are known to the manager. We assume throughout the paper that $\E[|P_t|] < +\infty$ to avoid irrelevant technical discussions. Moreover, the range of $R_t$ is a closed interval whose left bound $\rlt$ and right bound $\rrt$ are known and are such that $\rrt - \rlt \leq 2C$ (otherwise, the problem~\eqref{main-prob} below is not feasible). They will play an important role in our results. (We remind the reader that the range of a random variable is the set of values it can take, independently of the probability measure.) The values $P_t$ and $R_t$ are revealed only at the end of period $t$. In particular, the manager has to decide the amount $x_t$ before knowing their values. The problem can be modeled as follows:

\begin{equation}\label{main-prob}\tag{P}
\begin{array}{rll}
 \text{minimize}  & \ds{\E\left[\sum_{t=1}^T P_t x_t + \sum_{t=1}^T h_ts_t + \psi(s_{T})\right]} \\[2ex]
   \text{s.t. } & s_t = s_{t-1} + x_t  + R_t & \forall t \in [T] \\[1ex]
& s_t \in [0,S] & \forall t \in [T] \\[1ex]
& |x_t+R_t| \leq C & \forall t \in [T] \, ,
\end{array}
\end{equation}
{\sloppy where $x_t$ is a policy that can only depend on $(P_1,P_2,\ldots,P_{t-1})$ and $(R_1,R_2,\ldots,R_{t-1})$. We recall that the constraints have to be satisfied for every realization.\par}

\subsection{Main contributions}

Our contributions are mostly theoretical, even if each of them may find practical relevance. 

We first provide a necessary and sufficient condition for the initial inventory to be feasible, i.e., for the existence of a policy ensuring constraint satisfaction for every realization of the random variables. This condition can be checked in linear time.

Define $a_{T+1} \coloneqq 0$ and $b_{T+1} \coloneqq S$, and
    \[
        a_t \coloneqq \max(0,a_{t+1}  +\rrt -\rlt  - C) \quad \text{and} \quad b_t \coloneqq \min(S, b_{t+1} -\rrt +\rlt + C) \, ,
    \] for $t = T, T-1, \ldots, 1$.

\begin{proposition}\label{prop:interval-feas}
    For $t \in [T+1]$, an inventory $s_{t-1} \in [0,S]$ is feasible (for the subsequent periods) if and only if the inequalities
    \begin{enumerate*}[label=\textup{(\roman*)}, ref=(\roman*)]
        \item\label{st-1} $a_t \leq s_{t-1} \leq b_t$ and 
        \item\label{rt} $r_{t'}^\textup{right} -r_{t'}^\textup{left}\leq b_{t'+1} - a_{t'+1}$ for $t' = t,\ldots,T$ 
       \end{enumerate*} are simultaneously satisfied.
\end{proposition}

Our second contribution is a theorem showing that even in the presence of $R_t$, there is an optimal policy with the very specific structure as in the works by Charnes, Drèze, and Miller~\cite{charnes1966decision}, {Rempa{\l}a}~\cite{rempala1994optimal}, and Secomandi~\cite{secomandi2010optimal}. To ease the statement of the theorem, we set: 
\[
 \begin{array}{r}
\ell_t(s_{t-1}) = \max( - C-\rlt +s_{t-1},a_{t+1}-\rlt) \\
u_t(s_{t-1}) = \min(C-\rrt+s_{t-1},b_{t+1}-\rrt) \, .
\end{array}
\]

\begin{theorem}\label{thm:struc}
    Suppose $\psi$ convex and continuous on $[0,S]$. Then there exist measurable functions $f_t \colon \R^{t-1} \to \overline\R$ such that the policy 
    \[
    x_t^{\star}(s_{t-1},P_{[t-1]}) = \left\{ 
    \begin{array}{ll}  
      
       \ell_t(s_{t-1})-s_{t-1}& \text{if $ \ell_t(s_{t-1})>f_t(P_{[t-1]})$,} \\[1.5ex]
        u_t(s_{t-1})-s_{t-1}& \text{if $u_t(s_{t-1}) < f_t(P_{[t-1]})$,} \\[1.5ex]
        f_t(P_{[t-1]})-s_{t-1} &  \text{otherwise,}
    \end{array}
    \right.
    \]
    is feasible and optimal when $s_0$ is feasible.
   
    In case the $P_t$ are Markovian, then $f_t$ can be expressed as a function of $P_{t-1}$ only, and in case the $P_t$ are independent, then $f_t$ is a constant (does not depend on the realization of prices).
\end{theorem}

Note that the policy can also be defined by requiring $x_t^\star(s_{t-1},P_{[t-1]}) + s_{t-1}$ to be the projection
of  $f_t(P_{[t-1]})$ on $[\ell_t(s_{t-1}),u_t(s_{t-1})]$.

{\sloppy The proof will make clear that the functions $f_t$---and thus the optimal solution---depend crucially on the distribution of the $R_t$. This is not completely intuitive because at first glance, the $R_t$ are only taken into account in a ``robust'' way, i.e., without taking into account their probability measure.

The following example shows that changing the distribution of the $R_t$, even without changing their range or their expectation, can change both the optimal policy and the optimal value.\par}

\begin{example}[The distribution of the $R_t$ matters]\label{concre-ex}
Consider the case where $T=2$, $\psi=0$, $h_1=h_2=0$, $C=5$, and $S=10$, the prices are independent with $\E[P_2] > 0$ and $\E[P_1]=\frac{3}{5}\E[P_2]$, the range of $R_1$ is $[-4,4]$, the range of $R_2$ is $[-1,1]$, and $\E[R_1]=0$. By definition,
\[
a_2=0, \quad b_2=10, \quad a_1=3, \quad b_1=7 \, .
\]
At $t=2$, the decision must satisfy $\max(-4,1-s_1) \leq x_2 \leq \min(4,9-s_1)$, and since $\E[P_2] > 0$, an optimal decision is $x_2=\max(-4,1-s_1)$. Take $s_0=5$. At $t=1$, the constraints reduce to $4 \leq s_0+x_1 \leq 6$. Set $y \coloneqq s_0+x_1$, so that $s_1=y+R_1$. Since $\max(-4,1-y-R_1)=1-y-R_1+(R_1-5+y)^+$ and $\E[R_1]=0$, the expected cost is
\[
\E[P_1](y-5)+\E[P_2]\Bigl(1-y+\E\bigl[(R_1-5+y)^+\bigr]\Bigr) \, .
\]
This is a convex function of $y$. When $R_1$ has a continuous distribution, its derivative is $\E[P_2]\bigl(\P(R_1>5-y)-\frac{2}{5}\bigr)$, so that the optimal target $f_1$ is the solution of $\P(R_1>5-y)=\frac{2}{5}$ in $[4,6]$ whenever such a solution exists, which is the case for the two distributions below.

If $R_1$ is uniformly distributed on $[-4,4]$, then $\P(R_1>5-y)=\frac{1}{8}(y-1)$, so that $f_1=4.2$, the optimal decision is $x_1^\star=-0.8$, and the optimal value is $-3.04\,\E[P_2]$. If $R_1$ has the triangular density $r \mapsto \frac{1}{16}(4-|r|)$ on $[-4,4]$, then $\P(R_1>5-y)=\frac{1}{32}(y-1)^2$ for $y \leq 5$, so that $f_1=1+\frac{8}{\sqrt 5}\approx 4.578$, the optimal decision is $x_1^\star\approx-0.422$, and the optimal value is $-\bigl(2.4+\frac{32\sqrt5}{75}\bigr)\E[P_2]\approx-3.354\,\E[P_2]$. Although the two distributions have the same range and the same expectation, the optimal decisions at $t=1$ differ, and the optimal value in the second case is about $10.3\%$ larger in absolute value than in the first case.

More generally, for $C\geq 4$, the same computation shows that $f_1$ is the projection on $[4,6]$ of $C-q$, where $q$ is the quantile of order $\frac{3}{5}$ of $R_1$. As $C$ increases, $f_1$ reaches the bound $6=S-r_1^{\textup{right}}$ for $C\geq 6+q$, i.e., for $C\geq 6.8$ in the uniform case and for $C\geq 6.42$ approximately in the triangular case. From then on, the optimal policy no longer depends on the distribution of $R_1$, and for $C\geq S$ we recover the bang-bang policy of Theorem~\ref{thm:xmax-infty} below, since the constraint $|x_t+R_t|\leq C$ is then implied by $s_{t-1},s_t\in[0,S]$.
\end{example}

The last part of Example~\ref{concre-ex} is an instance of a general result. Our third contribution shows that when $C = +\infty$, the problem becomes tractable in some sense. This might be relevant in practice. The result is also relevant for getting an a priori lower bound on the optimal value of the problem when the maximal variation is bounded. One of the messages of the next result is that when $C = +\infty$, except for the last time period, optimal strategies consist always in setting $x_t$ to one of the two bounds of its feasibility interval. (Such strategies are called ``bang-bang'' in the terminology of optimal control \cite{bellman1956bang}.) This is mostly due to the linearity of the objective function, but interestingly such policies are also optimal for any bounded measurable $\psi$, even if it is non-convex and non-continuous.

When $C = +\infty$, we have $a_t = 0$ and $b_t = S$ for all $t \in [T+1]$. The next theorem---or more precisely its proof---shows that the third case of the optimal policy in Theorem~\ref{thm:struc} does not then occur for $t<T$. Moreover, this theorem has several noteworthy features:
\begin{itemize}
\item neither convexity nor continuity of $\psi$ is required;
\item $\psi$ affects the optimal policy only at time $t=T$;
\item the optimal policy at time $t < T$ does not depend on the distribution of the $R_t$'s;
\item the only influence of the distribution of the random variables after time $t$ on the optimal policy at time $t$ is through the distribution of the prices at time $t+1$.
\end{itemize}

\begin{theorem}\label{thm:xmax-infty}
    Suppose $C = +\infty$ and $\psi$ bounded. Then the policy given for $t <T$ by
     \[
    x_t^{\star}(s_{t-1},P_{[t-1]}) = \left\{ 
    \begin{array}{ll}  
    -\rlt - s_{t-1} & \text{if $\E\bigl[P_{t} | P_{[t-1]}\bigr] + h_t \geq \E\bigl[P_{t+1} | P_{[t-1]}\bigr] $,} \\[1.5ex]
      S  -\rrt - s_{t-1}   &  \text{otherwise,}
    \end{array}
    \right.
    \]
    is optimal.
\end{theorem}

In general, there is no simple expression for an optimal policy at time $t=T$ since it depends on $\psi$. It is even possible that there does not exist an optimal policy at time $t=T$ when $\psi$ is not continuous.

A last contribution of this paper deals with the case when the prices form a {\em martingale}, i.e., when they satisfy the relation $\E[P_t|P_{[t-1]}] = P_{t-1}$ for all $t \in [T]$, where $P_0$ is a given deterministic value. Martingales play a crucial role in mathematical finance, and in this area financial assets are often assumed to be of this form since this translates some fairness of the market; see~\cite{shreve2004stochastic}.
However, this assumption is not natural for intraday electricity prices, which exhibit strong daily patterns, and the following proposition is mostly motivated by theoretical considerations.

\begin{proposition} \label{prop:martin}
    Suppose $\psi = 0$ and $h_t \geq 0$ for all $t$. Assume furthermore that the prices (including $P_0$) are positive and form a martingale. Then, there is an optimal policy that does not depend on the past prices, given by
    \[
    x^{\star}_t(s_{t-1}) = \max(-C-\rlt,a_{t+1}-\rlt - s_{t-1}) \, .
    \]
\end{proposition}

\subsection{Motivation: reserve and intraday electricity markets}\label{subsec:appli}
\setlength{\parskip}{0pt}

The original motivation for this work comes from the operation of a battery energy storage system (BESS) on the electricity intraday market, while participating in the reserve market. Electricity markets include several ancillary services that are necessary to maintain the stability and reliability of the power system, including frequency control and operating reserves~\cite{perekhodtsev2004two,sogl2017}.
Battery storage is increasingly used to provide such services~\cite{cheng2016co}. These services can provide an important source of revenue for battery owners, and have been shown to potentially offer higher profits than energy arbitrage alone~\cite{walawalkar2007economics}. In particular, Frequency Containment Reserve (FCR), also known as primary control reserve, has been identified as an attractive application for battery storage~\cite{oudalov2007optimizing}.

Consider a battery that participates in the FCR market for a given delivery day. The amount of reserve that the battery commits to provide is determined on the previous day. During the delivery day, however, the reserve may be activated by the transmission system operator, and the resulting change in the battery's state of charge is therefore not controlled by the battery owner. At the same time, the owner can trade energy on the intraday market in order to manage the battery's state of charge and comply with the reserve commitment. Intraday prices are also uncertain and are revealed only after the corresponding trading decisions have been made. The owner therefore faces a problem of managing the battery under two sources of uncertainty: the evolution of intraday prices and the activation of the reserve.

This situation can be represented within our model by interpreting the inventory $s_t$ as the battery's state of charge (SoC), and the random variable $R_t$ as the energy variation resulting from reserve activation. The reserve commitment made on the previous day determines bounds on the possible values of $R_t$, while $x_t$ represents the amount of energy bought or sold on the intraday market. The reserve commitment is made through the choice of $\rlt$ and $\rrt$. This is why the constraints of the problem are imposed surely rather than almost surely. In this application, there is no holding cost, so that $h_t=0$. The constraint $|x_t+R_t|\leq C$ on the maximal variation reflects the technical limitation on the variation of the battery's SoC. In particular, the case $C=+\infty$ corresponds to the fast-charging case.

Actual battery models also account for charging and discharging inefficiencies: the amount of energy paid for when charging is larger than the corresponding increase in the battery's SoC, while the amount of energy received when discharging is smaller than the corresponding decrease in its SoC. It is easy to modify our model to account for such inefficiencies. However, the structural results developed in this paper do not appear to extend to this more general setting. For this reason, our results focus on the lossless case relevant to the theoretical analysis.

The problem is inherently multi-day. At the end of each day, the battery owner has to consider not only the current intraday operations, but also the reserve commitments made for the following day. This provides a natural interpretation of the terminal cost $\psi(s_T)$: it represents the cost associated with starting the following day with a given SoC, taking into account the decisions made for the next day's reserve market. More generally, $\psi$ can be viewed as a continuation cost summarizing the future use of the battery beyond the time horizon considered here. The choice of an appropriate expression for $\psi$ deserves further study. Note, however, that in the fast-charging case ($C=+\infty$), Theorem~\ref{thm:xmax-infty} shows that such a $\psi$ is actually unnecessary when the distribution of $P_1$ for the following day is known at time $t=T$.

The battery application should be seen as a stylized motivation. Two assumptions of our model deserve a comment, in addition to the absence of inefficiencies discussed above. First, the manager decides the amount bought or sold before knowing the price. This is the case for auction-based trading, such as the pan-European intraday auctions introduced on 13 June 2024~\cite{entsoe2024ida}, where orders are submitted before the clearing price is known. For continuous intraday trading, where each trade is concluded at a known price, our model is only an approximation. Second, the reserve activations are assumed to be independent of the prices. In practice, FCR activations are driven by frequency deviations, i.e., by real-time imbalances, which may be correlated with intraday prices. We neglect this correlation here.


\section{Dynamic programming}

Following the standard methodology of dynamic programming, we define for $t \in [T]$ the value function 
$J_t \colon \R^t  \to \Rbar$ as follows. For $t \in [T]$, we set $J_t(s,P_{[t-1]})$
as the optimal value of the one-dimensional optimization problem
\[
\begin{array}{rl}
    \text{minimize} &  \E\bigl[P_tx + h_t(s+x+R_t) + J_{t+1}(s + x  +R_t,P_{[t]})|P_{[t-1]}\bigr]\\[2ex]
     \text{s.t.} 
     & a_{t+1} - \rlt \leq s + x  \leq b_{t+1} - \rrt \\[1ex]
     &  -C-\rlt \leq x \leq C-\rrt
\end{array}
\]
if $s$ lies in $[0,S]$, and $+\infty$ otherwise. For $t=T+1$, we set
\[
J_{T+1}(s,P_{[T]}) \coloneqq \left\{ \begin{array}{ll} \psi(s) & \text{if $s \in [0,S]$,} \\ +\infty & \text{otherwise.}
\end{array} \right.
\]
It is useful to define the problem faced at time $t$.
\begin{equation}\label{main-prob-t}\tag{$\text{P}_t$}
\begin{array}{rll}
   \text{\textup{minimize}}  & \ds{\E\left[\sum_{t'=t}^T P_{t'}x_{t'} + \sum_{t'=t}^Th_{t'}s_{t'}+\psi(s_{T}) \bigg| P_{[t-1]}\right]} \\
   \text{\textup{s.t.}}  & s_{t'} = s_{t'-1} + x_{t'} 
   + R_{t'} & \forall t' \in \{t,\ldots,T\} \\
& s_{t'} \in [0,S] & \forall t' \in \{t,\ldots,T\}\\
& |x_{t'}
+R_{t'}| \leq C & \forall t' \in \{t,\ldots,T\} \, ,
\end{array}
\end{equation}
{\sloppy where $x_{t'}$ is a policy that can only depend on $(P_1,P_2,\ldots,P_{t'-1})$ and $(R_t,R_{t+1},\ldots,R_{t'-1})$.
Problem~\eqref{main-prob-t} when $t=1$ is exactly \eqref{main-prob}.\par}

The following fact is standard and results from the principle of dynamic programming. We omit the proof since it can be established via routine arguments.

\begin{proposition}\label{prop:prog-dyn}
    Let $s_0 \in [0,S]$ be such that~\eqref{main-prob} is feasible. Then its optimal value is given by $J_1(s_0)$. More generally, for $s_{t-1} \in [0,S]$ such that~\eqref{main-prob-t} is feasible and for any $P_{[t-1]}$, the optimal value of~\eqref{main-prob-t} is given by $J_t(s_{t-1},P_{[t-1]})$.
\end{proposition}

A concrete consequence of Proposition~\ref{prop:prog-dyn} is that an optimal solution of~\eqref{main-prob} can be obtained as a policy $\pi_t \colon [0,S] \times \R^{t-1} \to [-C-\rlt,C-\rrt]$ depending only on the current state of charge $s_{t-1}$ and the past prices $P_{[t-1]}$. Standard approaches based on dynamic programming rely on this property to solve the problem by backward induction (often coupled with discretizations of the states).

We finish the section with an (almost) obvious property.

\begin{lemma}\label{lem:convex}
    If $\psi$ is convex, then the function $s \mapsto J_t(s,P_{[t-1]})$ is convex as well for all $t$ and every realization of $P_{[t-1]}$.
\end{lemma}

\begin{proof}
By Proposition~\ref{prop:interval-feas}, we can focus on the behavior of the map $J_t$ on an interval, on which it takes finite values. The convexity of $s_{t-1} \mapsto J_t(s_{t-1},P_{[t-1]})$ is a consequence of~\eqref{main-prob-t} being a convex program:
     if $(x_{t'})_{t'=t,\ldots,T}$ and $(x'_{t'})_{t'=t,\ldots,T}$ are feasible solutions associated respectively with $s_{t-1} = s$ and $s_{t-1} = s'$ 
    , then $(\lambda x_{t'} + (1-\lambda) x'_{t'})_{t'=t,\ldots,T}$ is a feasible solution associated with $s_{t-1} = \lambda s + (1-\lambda) s'$ (the constraints are convex and hold realization by realization), and its cost is at most $\lambda$ times the cost of $(x_{t'})$ plus $(1-\lambda)$ times the cost of $(x'_{t'})$, since the objective is the sum of a linear function of the decisions and the states and of the convex function $\psi(s_T)$.
\end{proof}

\section{Proofs of the main results}

This section gathers the proofs of the main results, namely Proposition~\ref{prop:interval-feas}, Theorem~\ref{thm:struc}, Theorem~\ref{thm:xmax-infty}, and Proposition~\ref{prop:martin}.

\begin{proof}[Proof of Proposition~\ref{prop:interval-feas}]
The proof works by backward induction on $t$. Note that the case $t = T+1$ is obviously true: (\hyperref[main-prob-t]{P$_{T+1}$}) is then a problem with no variable and thus always feasible. Consider now the case when $t \leq T$.

Suppose that conditions~\ref{st-1} and~\ref{rt} hold. By definition of $a_{t+1}$ and $b_{t+1}$, condition~\ref{rt} implies $a_{t+1} -r_t^\textup{left} - s_{t-1}  \leq b_{t+1} - r_t^\textup{right}-s_{t-1}$. By condition~\ref{st-1}, the definition of $b_t$ leads to $-C\leq b_{t+1} - \rrt + \rlt -s_{t-1}$ which implies $-C-r_t^\textup{left} \leq b_{t+1}-r_t^\textup{right}-s_{t-1}$ 
, and the definition of $a_t$ leads to $a_{t+1}+\rrt - \rlt \leq C $ which implies  $a_{t+1} -r_t^\textup{left} - s_{t-1} \leq C-r_t^\textup{right}$. Therefore, the interval $[-C-r_t^\textup{left},C-r_t^\textup{right}]$ and the interval $[a_{t+1} -r_t^\textup{left} - s_{t-1} , b_{t+1} -r_t^\textup{right}-s_{t-1}]$ have a nonempty intersection. Pick any $x$ in this intersection. We have then $a_{t+1} -r_t^\textup{left} \leq s_{t-1} + x  \leq b_{t+1} - r_t^\textup{right}$ and $|x+R_t| \leq C$. This implies $a_{t+1} \leq s_{t-1}+x+R_t \leq b_{t+1}$ for every realization of $R_t$, and thus feasibility of (\hyperref[main-prob-t]{P$_{t+1}$}) by induction. Since $0\leq a_{t+1} \leq b_{t+1} \leq S$, we get feasibility of \eqref{main-prob-t}.

Suppose now that condition~\ref{st-1} or condition~\ref{rt} does not hold for $t$. Consider first the case when $a_t > s_{t-1}$. Since $s_{t-1} \geq 0$, we have $s_{t-1} < a_{t+1}  +\rrt  -\rlt - C$. Choose $x$ such that $|x+R_t| \leq C$ for every realization of $R_t$. Then, $s_{t-1} <a_{t+1} +\rrt -\rlt  -R_t-x_t$ for every realization of $R_t$. And we have, $s_{t-1} + x + \rlt  < a_{t+1} $ for all $x$ such that $|x + R_t| \leq C$. This means that no $x$ can make that $s_t$ will satisfy condition~\ref{st-1} for $t+1$. By induction, this implies that (\hyperref[main-prob-t]{P$_{t+1}$}) is not feasible, and thus \eqref{main-prob-t} is not feasible either. Similarly for $b_t < s_{t-1}$. Consider finally the case when $\rrt - \rlt  > b_{t'+1} - a_{t'+1}$ for some $t' \in \{t,\ldots,T\}$. If $t' > t$, then we apply induction to get that (\hyperref[main-prob-t]{P$_{t'}$}) is not feasible, and thus that \eqref{main-prob-t} is not feasible either. If $t' = t$, then $ \rrt -\rlt  > b_{t+1} - a_{t+1}$, which means that no $x$ can make $s_{t-1} + x + \rlt > a_{t+1}$ and $s_{t-1} + x  + \rlt < b_{t+1}$ be verified simultaneously, i.e., no $x$ can make that $s_t$ will satisfy condition~\ref{st-1} for $t+1$. By induction, this implies that (\hyperref[main-prob-t]{P$_{t+1}$}) is not feasible, and thus \eqref{main-prob-t} is not feasible either.
\end{proof}

\begin{proof}[Proof of Theorem~\ref{thm:struc}] For a realization of $P_{[t-1]}$, set
\[
\varphi \colon s \in \R \longmapsto \E\bigl[P_t +h_t|P_{[t-1]}\bigr]s+ \E\bigl[J_{t+1}(s  + R_t,P_{[t]})|P_{[t-1]}\bigr] \in \overline \R \, .
\]
By Lemma~\ref{lem:convex}, it is a convex function. Assume that $s_0$ is feasible, so that condition~\ref{rt} of Proposition~\ref{prop:interval-feas} holds for all $t$, and set $I_t \coloneqq [a_{t+1}-\rlt,\, b_{t+1}-\rrt]$, which is then a nonempty interval. For $y \in I_t$, we have $y+R_t \in [a_{t+1},b_{t+1}]$ for every realization of $R_t$, and thus $\varphi$ is finite on $I_t$.

We first check by backward induction on $t$ that $s \mapsto J_t(s,P_{[t-1]})$ is continuous on $[a_t,b_t]$ and that $\varphi$ is continuous on $I_t$, for every realization of the prices. For $t=T+1$, the map $J_{T+1}$ coincides with $\psi$ on $[0,S]$, which is continuous by assumption. Suppose that $J_{t+1}(\cdot,P_{[t]})$ is continuous on $[a_{t+1},b_{t+1}]$. In any feasible solution of (\hyperref[main-prob-t]{P$_{t+1}$}), we have $|x_{t'}| = |s_{t'}-s_{t'-1}-R_{t'}| \leq K$, where $K \coloneqq S + \max_{t'}\bigl(|r_{t'}^\textup{left}| + |r_{t'}^\textup{right}|\bigr)$. Hence, for $z \in [a_{t+1},b_{t+1}]$,
\[
|J_{t+1}(z,P_{[t]})| \leq \max_{[0,S]}\psi + \sum_{t'=t+1}^T \bigl(K\,\E[|P_{t'}|\,|P_{[t]}] + |h_{t'}|S\bigr) \, ,
\]
which is an integrable bound that does not depend on $z$. By dominated convergence, $\varphi$ is continuous on $I_t$. By the change of variable $x = y - s$, we get, for $s \in [a_t,b_t]$,
\begin{equation}\label{eq:Jt-phi}
J_t(s,P_{[t-1]}) = -\E[P_t|P_{[t-1]}]s + h_t\E[R_t] + \min\bigl\{\varphi(y) \colon \ell_t(s) \leq y \leq u_t(s)\bigr\} \, ,
\end{equation}
where $[\ell_t(s),u_t(s)]$ is nonempty (Proposition~\ref{prop:interval-feas} ensuring that $s_{t-1} = s$ is feasible). Using the fact that $\ell_t$ and $u_t$ are continuous, it is easy to show that $J_t(\cdot,P_{[t-1]})$ is continuous on $[a_t,b_t]$ as well---either by an elementary direct argument or by Berge's maximum theorem---which completes the induction.

Since $\varphi$ is continuous on the compact interval $I_t$, it attains its minimum on $I_t$, and we define $f_t(P_{[t-1]})$ as the smallest minimizer of $\varphi$ on $I_t$. (The measurability of $f_t$ follows from standard measurable selection arguments.) Moreover, we emphasize that $\varphi$, and thus $f_t$, depends on the distribution of $R_t$.

Assume that \eqref{main-prob-t} is feasible, i.e., that $s_{t-1} \in [a_t,b_t]$. According to Proposition~\ref{prop:prog-dyn}, its optimal value is equal to $J_t(s_{t-1},P_{[t-1]})$, which is given by~\eqref{eq:Jt-phi}.

{\sloppy If $f_t(P_{[t-1]}) < \ell_t(s_{t-1})$, then, $\varphi$ being convex, it is non-decreasing on $I_t \cap [f_t(P_{[t-1]}),+\infty)$ and this minimum is attained on the bound $\ell_t(s_{t-1})$, which shows that $x^\star(s_{t-1},P_{[t-1]}) = \ell_t(s_{t-1}) - s_{t-1}$ provides an optimal policy in that case. If $f_t(P_{[t-1]}) > u_t(s_{t-1})$, then $\varphi$ is non-increasing on $I_t \cap (-\infty,f_t(P_{[t-1]})]$ and this minimum is attained on $u_t(s_{t-1})$, which shows that the quantity $x^\star(s_{t-1},P_{[t-1]}) = u_t(s_{t-1}) - s_{t-1}$ provides an optimal policy in that case. Otherwise, $f_t(P_{[t-1]})$ belongs to the interval and minimizes $\varphi$ on $I_t$, hence on the interval, and the quantity $x^\star(s_{t-1},P_{[t-1]}) = f_t(P_{[t-1]}) - s_{t-1}$ provides an optimal policy.\par}

In case the $P_t$ are Markovian, a backward induction based on~\eqref{eq:Jt-phi} shows that $J_t(s,P_{[t-1]})$ depends on $P_{[t-1]}$ only through $P_{t-1}$; hence $\varphi$ depends only on $P_{t-1}$, and so does $f_t$. In case the $P_t$ are independent, the same induction shows that $J_t$ does not depend on the prices at all; hence $\varphi$ does not depend on $P_{[t-1]}$, and $f_t$ is a constant.
\end{proof}

\begin{proof}[Proof of Theorem~\ref{thm:xmax-infty}]
    For $t' \geq t$, denote by $\theta_{t,t'}$ the random variable $\E\bigl[P_{t'} | P_{[t-1]}\bigr]$. We prove by backward induction that $J_t(s_{t-1},P_{[t-1]})$ is of the form  $g_t(P_{[t-1]}) -\theta_{t,t} s_{t-1}$ for all $s_{t-1} \in [0,S]$, for some function $g_t \colon \R^{t-1} \to \R$. Recall that, since $C=+\infty$, we have $a_{t+1} = 0$ and $b_{t+1} = S$ for all $t$.
    
    Let $s_{T-1} \in [0,S]$. The quantity $J_T(s_{T-1},P_{[T-1]})$ is by definition the optimal value of
    \[
\begin{array}{rl}
    \text{minimize} &  (\theta_{T,T}+h_T)x + h_Ts_{T-1} + h_T\E[R_T]+ \E\bigl[\psi(s_{T-1} + x + R_T)\bigr]\\
     \text{s.t.} & -r_T^\textup{left} \leq s_{T-1} + x  \leq S - r_T^\textup{right} \, .
\end{array}
\]
By the change of variable $s = s_{T-1} + x $, the quantity $J_T(s_{T-1},P_{[T-1]})$ is equal to
\[
\begin{split}
&\inf\left\{(\theta_{T,T}+h_T)s + \E\bigl[\psi(s + R_T)\bigr] \colon s \in [-r_T^\textup{left}, S - r_T^\textup{right}] \right\} \\
&\qquad + h_T\E[R_T] -\theta_{T,T}s_{T-1} \, ,
\end{split}
\]
which has the desired form.

Assume now that $J_{t+1}(s_t,P_{[t]})$ is of the form  $g_{t+1}(P_{[t]}) -\theta_{t+1,t+1}s_t$ for all $s_t \in [0,S]$, for some function $g_{t+1} \colon \R^{t} \to \R$. We want to prove that $J_t(s_{t-1},P_{[t-1]})$ has a similar form for all $s_{t-1} \in [0,S]$. The quantity $J_t(s_{t-1},P_{[t-1]})$ is by definition the optimal value of
    \[
\begin{array}{rl}
    \text{minimize} &  (\theta_{t,t}+h_t)x + h_ts_{t-1}+ h_t\E[R_t] +\E\bigl[J_{t+1}(s_{t-1} + x + R_t,P_{[t]})|P_{[t-1]}\bigr]\\
     \text{s.t.} & -\rlt \leq s_{t-1} + x  \leq S - \rrt \, .
\end{array}
\] Using the induction hypothesis, the tower property $\E[\theta_{t+1,t+1}|P_{[t-1]}] = \theta_{t,t+1}$, and the independence of $R_t$ and the prices, $J_t(s_{t-1},P_{[t-1]})$ is thus the optimal value of
    \[
\begin{array}{rl}
    \text{minimize} &   (\theta_{t,t}+h_t)x + h_ts_{t-1} + h_t\E[R_t] \\
    & {}+ \E\bigl[g_{t+1}(P_{[t]})|P_{[t-1]}\bigr] -\theta_{t,t+1}(s_{t-1} + x  + \E[R_t])\\
     \text{s.t.} & -\rlt \leq s_{t-1} + x  \leq S - \rrt \, .
\end{array}
\] 
By the change of variable $s = s_{t-1} + x $, we get that $J_t(s_{t-1},P_{[t-1]}) = g_t(P_{[t-1]}) - \theta_{t,t}s_{t-1}$, with
\begin{equation}\label{eq:gt}
\begin{split}
    g_t(P_{[t-1]}) \coloneqq {}& \E\bigl[g_{t+1}(P_{[t]})|P_{[t-1]}\bigr] + (h_t- \theta_{t,t+1})\E[R_t] \\
    & + \inf_{s\in [-\rlt, S- \rrt]}(h_t + \theta_{t,t}-\theta_{t,t+1})s \, .
\end{split}
\end{equation}
By linearity, the infimum in the previous expression is attained at $s = -\rlt$ if $h_t + \theta_{t,t}-\theta_{t,t+1} \geq 0$ and at $s = S - \rrt$ otherwise, which translates immediately into the statement about the optimal policy with the help of Proposition~\ref{prop:prog-dyn}.
\end{proof}

\begin{proof}[Proof of Proposition~\ref{prop:martin}]
Since $s_0$ is feasible, Proposition~\ref{prop:interval-feas} implies that $J_t(\cdot,P_{[t-1]})$ is finite on $[a_t,b_t]$ for all $t$. We prove by backward induction that for all $t \leq T$ and every realization of $P_{[t-1]}$, we have
\begin{equation}\label{eq:incr}
J_t(s',P_{[t-1]}) - J_t(s,P_{[t-1]}) \geq -P_{t-1}(s'-s) \qquad \text{for all $a_t \leq s \leq s' \leq b_t$}
\end{equation}
(in other words, every subgradient of $s \mapsto J_t(s,P_{[t-1]})$ is at least $-P_{t-1}$), and that an optimal policy is given by $x_t^\star = \max(-C - \rlt,a_{t+1} - \rlt - s_{t-1})$.

Consider first the case $t=T$. Since $\psi=0$ and $\E[P_T|P_{[T-1]}] = P_{T-1}$, we have 
\[
J_T(s,P_{[T-1]}) = \inf_x P_{T-1}x + h_T(s+x+\E[R_T]) \, ,
\]
where the infimum is taken on $[\max(-C-r_T^\textup{left},   -r_T^\textup{left} -s),\min( C-r_T^\textup{right},S- r_T^\textup{right} -s)]$.
Since $P_{T-1} + h_T \geq 0$, we get an optimal decision $x_T^\star(s) = \max(-C-r_T^\textup{left},-r_T^\textup{left}-s)$, which is the announced policy since $a_{T+1}=0$,
and the equality $J_T(s,P_{[T-1]}) = (P_{T-1}+h_T)x_T^\star(s) + h_T s + h_T \E[R_T]$. For $s \leq s'$, we have $-(s'-s) \leq x_T^\star(s') - x_T^\star(s) \leq 0$, and thus $J_T(s',P_{[T-1]}) - J_T(s,P_{[T-1]}) \geq -(P_{T-1}+h_T)(s'-s) + h_T(s'-s) = -P_{T-1}(s'-s)$.

Suppose now that~\eqref{eq:incr} holds for $t+1$. Let us prove that it holds for $t$ and that an optimal policy is given by $x_t^\star = \max(-C - \rlt,a_{t+1} - \rlt - s_{t-1})$. Let
\[
Q_t(s,x,P_{[t-1]}) \coloneqq P_{t-1}x + h_t(s+x+\E[R_t]) + \E\bigl[J_{t+1}(s + x +R_t,P_{[t]})|P_{[t-1]}\bigr] \, .
\]
Let $x \leq x'$ be two feasible decisions for $s$. Then $s+x+R_t$ and $s+x'+R_t$ belong to $[a_{t+1},b_{t+1}]$ for every realization of $R_t$. Applying~\eqref{eq:incr} for $t+1$ realization by realization, taking the conditional expectation, and using the martingale property, we get 
\begin{equation}\label{subgrad}
\begin{split}
Q_t(s,x',P_{[t-1]}) - Q_t(s,x,P_{[t-1]}) &\geq \bigl(P_{t-1} + h_t  - \E\bigl[P_t|P_{[t-1]}\bigr]\bigr)(x'-x) \\
&= h_t(x'-x) \geq 0 \, .
\end{split}
\end{equation}
We have
\[
J_t(s,P_{[t-1]}) = \inf_x Q_t(s,x,P_{[t-1]}) \, ,
\]
where the infimum is taken on $[\max(-C-\rlt, a_{t+1}  -\rlt -s),\min( C-\rrt,b_{t+1}- \rrt -s)]$. Inequality~\eqref{subgrad} shows that the infimum is attained at $x_t^\star(s) =  \max(-C-\rlt,a_{t+1}-\rlt-s)$ and that $J_t(s,P_{[t-1]}) = Q_t(s,x_t^\star(s),P_{[t-1]})$.

Let $a_t \leq s \leq s' \leq b_t$. When $s,s' \geq a_{t+1} + C$, we have $x_t^\star(s) = x_t^\star(s') = -C - \rlt$ and, using again~\eqref{eq:incr} for $t+1$, the martingale property, and the non-negativity of $h_t$,
\[
J_t(s',P_{[t-1]}) - J_t(s,P_{[t-1]}) \geq (h_t - P_{t-1})(s'-s) \geq - P_{t-1}(s'-s) \, .
\]
When $s,s' \leq a_{t+1} + C$, we have $x_t^\star(s) = a_{t+1}-\rlt - s$ and $x_t^\star(s') = a_{t+1}-\rlt - s'$, so that $s + x_t^\star(s) = s' + x_t^\star(s')$ and
\[
J_t(s',P_{[t-1]}) - J_t(s,P_{[t-1]}) = P_{t-1}\bigl(x_t^\star(s')-x_t^\star(s)\bigr) = - P_{t-1}(s'-s) \, .
\]
The general case follows by splitting $[s,s']$ at $a_{t+1}+C$ and adding the two inequalities. In any case, we have that~\eqref{eq:incr} holds for $t$ and that an optimal policy is given by $x_t^\star = \max(-C - \rlt,a_{t+1} - \rlt - s_{t-1})$, as desired.
\end{proof}

\subsection*{Acknowledgments}
We would like to thank our colleagues at EDF R\&D, Quentin Jacquet and Cheng Wan, for the many stimulating discussions that helped shape the problem and highlight its industrial relevance. This research was supported by the FMJH Program Gaspard Monge for Optimization and Operations Research and their Interactions with Data Science. The authors also thank Ilyas Zeriouel for insightful discussions on the relevance of the function $\psi$ in the context of Theorem~\ref{thm:xmax-infty}.

ChatGPT (GPT-5.6 Luna) was used for language editing. Claude (Claude Opus 5.5) suggested minor adjustments to some statements and proofs, and helped to revise the manuscript after the reviews; all suggestions were verified by the authors. The authors remain fully responsible for the content of the manuscript.

\subsection*{Disclosure of interests}
The authors have no competing interests to declare that are relevant to the content of this article.

\bibliographystyle{amsplain}
\bibliography{mybibliography}

\end{document}